\documentclass[12pt, oneside]{amsart}
\usepackage[utf8]{inputenc}
\usepackage{amsmath}
\usepackage{amsthm}
\usepackage{amscd}
\usepackage{comment}
\usepackage[english]{babel}
\usepackage{tikz}
\usepackage{color,graphicx,amssymb,tikz-cd,wrapfig}
\usepackage{amsmath,amsthm,amsfonts,amssymb,stmaryrd}
\usepackage{bm}
\usepackage[rightcaption]{sidecap}
\usepackage[height=8in]{geometry}
\usepackage{hyperref}
\usepackage[figurename=Fig.]{caption}

\usepackage[T1]{fontenc}
\usepackage{combelow}
\usepackage{newunicodechar}

\usepackage{lipsum}   % For generating dummy text

\usepackage{xcolor}

\usepackage{enumerate}
\usepackage{pb-diagram}
\usepackage{graphicx} %package to manage images
\usepackage[all]{xy}
\usepackage{appendix}
\usetikzlibrary{intersections,calc,arrows.meta}

\title{Proper infiniteness does not imply \(K_1\)-injectivity}

\thanks{($*$) The second and third named authors were supported by a grant from the Danish Council for Independent Research, Natural Science}

\author{Alexander G. Ravnanger, Mikael Rørdam$^*$ and Ryo Toyota$^*$}
\address{ \noindent \newline 
	Department of Mathematical Sciences \newline 
	University of Copenhagen \newline
	Universitetsparken 5 \newline 
	2100 Copenhagen}
\email[]{agr@math.ku.dk, rordam@math.ku.dk, ryo.toyota@math.ku.dk}

\newtheorem{thm}{Theorem}[section]

\newtheorem{lem}[thm]{Lemma}
\newtheorem{cor}[thm]{Corollary}
\newtheorem{rmk}[thm]{Remark}

\newtheorem{prop}[thm]{Proposition}

\begin{document}

\begin{abstract}
We prove that there exists a properly infinite unital $C^*$-algebra that is not \(K_1\)-injective.
\end{abstract}

\maketitle

\section{Introduction}
Given a unital \(C^*\)-algebra \(A\), there is a natural map 
\[\omega_A \colon U(A)/U_0(A) \to K_1(A)\]
mapping the homotopy class of a unitary in \(A\) to its \(K_1\)-class. Here $U(A)$ denotes the unitary group of $A$ and $U_0(A)$ is the connected component of the identity. The \(C^*\)-algebra \(A\) is called \textit{\(K_1\)-injective},  \textit{\(K_1\)-surjective}, respectively, \textit{\(K_1\)-bijective}, if \(\omega_A\) is injective, surjective, respectively, bijective. Large classes of $C^*$-algebras are known to be $K_1$-bijective, for example $C^*$-algebras with stable rank one (see \cite[Theorem~2.10]{RieffelNoncommutativeTori} for the $K_1$-injectivity and 
\cite[Theorem~10.10]{RieffelStableRank} for the $K_1$-surjectivity), and unital simple purely infinite $C^*$-algebras \cite[Theorem~1.9]{CuntzKTheory}. On the other hand, Toms recently proved that there exists a simple, separable, unital, infinite dimensional, nuclear (stably finite) AH-algebra that is not $K_1$-injective, \cite{toms2026simple}.

This paper concerns properly infinite $C^*$-algebras. Recall that a projection $p$ in a $C^*$-algebra is  \emph{properly infinite} if it is equivalent to two mutually orthogonal sub-projections of itself. A unital $C^*$-algebra $A$ is called \emph{properly infinite} if its unit is a properly infinite projection. Equivalently, a unital $C^*$-algebra is properly infinite if it contains a unital copy of the Cuntz algebra $\mathcal{O}_\infty$. 

Every unital properly infinite $C^*$-algebra $A$ is $K_1$-surjective, see \cite[Exercise~8.9]{RLLAnIntroductionKTheory}. Moreover, every element of $K_0(A)$ is represented by a full properly infinite projection in $A$, and two such projections represent the same $K_0$-class if and only if they are Murray--von Neumann equivalent in $A$, \cite[Theorem~1.4]{CuntzKTheory}, see also \cite[Exercises~4.6 and~4.9]{RLLAnIntroductionKTheory}. However, it has been open if every properly infinite unital $C^*$-algebra is also \(K_1\)-injective. The relevance of this question was implicit in the work of Cuntz, and it was formally asked in \cite[Question~2.9]{BRRProperlyInfinite}. It appears as Problem LXI in \cite{STW99problems}. In this paper, we answer it in the negative:

\begin{thm}\label{main theorem}
    There exists a properly infinite unital $C^*$-algebra that is not $K_1$-injective.
\end{thm}

\noindent
The usefulness of having \(K_1\)-injectivity for properly infinite \(C^*\)-algebras comes up, for example, in the classification program for simple $C^*$-algebras, and is related to the $KK$-uniqueness problem, \cite[Discussion preceding Question~5.22]{CGSTWClassifyingHomomorphism}. Although Szab\'o recently resolved the $KK$-uniqueness problem by establishing $K_1$-injectivity for a certain class of properly infinite $C^*$-algebras, \cite{SzaboUniqueness}, the general question of $K_1$-injectivity for properly infinite unital $C^*$-algebra has remained open. Further consequences of Theorem~\ref{main theorem} were given in \cite{BRRProperlyInfinite}, see  Theorem~\ref{thm BRR} below and Corollary~\ref{cor:BRR} at the end of the paper.

We show that there exists a properly infinite unital \(C^*\)-algebra that is not \(K_1\)-injective by showing that the two equivalent conditions of Theorem~\ref{thm BRR} below by Blanchard, Rohde and Rørdam cannot hold. Recall that for a compact Hausdorff space $X$, a $C^*$-algebra $A$ is called a \emph{$C(X)$-algebra} if it is equipped with a unital $^*$-homomorphism from $C(X)$ to the center of its multiplier algebra. If $A$ is unital we will often identify $C(X)$ with its image in $A$. For a $C(X)$-algebra $A$, we put $I_x:=C_0(X\setminus \{x\})A$, which is an ideal of $A$. The quotient $A_x:=A/I_x$ is called the \emph{fiber} of $A$ at $x$.

\begin{thm}[{\cite[Theorem~5.5]{BRRProperlyInfinite}}]\label{thm BRR}
    The following are equivalent. 
    \begin{enumerate}
        \item Every properly infinite unital \(C^*\)-algebra is \(K_1\)-injective. 
        \item For every compact Hausdorff space $X$, whenever \(A\) is a \(C(X)\)-algebra such that \(A_x\) is properly infinite for every \(x \in X\), then \(A\) is properly infinite. 
    \end{enumerate}
\end{thm}

\noindent In Section~2, we construct for each unital $C^*$-algebra $B$ a Hilbert $C(X)$-module $E$, where $X$ is the state space of $B$, on which both $B$ and $C(X)$ act as adjointable operators. We show, using Glicksberg's fixed-point theorem, that if $B$ contains a non-unitary isometry $s$, then $\Omega$ and $s \, \Omega$ are not homotopic in the ``unit sphere'' of $E$, where $\Omega \in E$ is a certain canonical unit vector in $E$. See Lemma~\ref{lem_homotopy} for the precise statement.

In Section~3, we specialize to the case where $B$ is the Cuntz algebra $\mathcal{O}_2$. We
construct a unital properly infinite $C(X)$-algebra $A$ realized as a sub-$C^*$-algebra of $\mathcal{L}(E)$, the $C^*$-algebra of adjointable operators on $E$, where $E$ is the Hilbert $C(X)$-module constructed in Section~2. We consider two projections $p$ and $q$ in $A$, which are (Murray--von Neumann) equivalent by construction, but not homotopic, by the non-homotopy result of Section~2. Then we prove that $1_A-p$ and $1_A-q$ are full and properly infinite under the assumption that condition (ii) in Theorem \ref{thm BRR} holds, and we show how this leads to a contradiction.

We end by stating some consequences of our main theorem, using the results of \cite{BRRProperlyInfinite}, including giving a concrete example of a properly infinite $C^*$-algebra that is  not $K_1$-injective.

% \color{red}

% Let $\mathcal{O}_{\infty}$ be the Cuntz algebra
% on infinitely many generators, and let
% $\mathcal{T}_2$ be the Cuntz--Toeplitz algebra
% on two generators.

% It was shown in \cite[Theorem~5.5]{BRRProperlyInfinite} that statements in Theorem~\ref{thm BRR} are equivalent to the $K_1$-injectivity of the universal unital free product $\mathcal{O}_{\infty}*\mathcal{O}_{\infty}$. The analogous result for $\mathcal{T}_2*\mathcal{T}_2$ was established in \cite[Proposition~4.2]{BlancharfProperlyInfinite}. As a consequence of our main theorem, we obtain the following corollary.

% \begin{cor}
%     The universal unital free products $\mathcal{O}_{\infty}*\mathcal{O}_{\infty}$ and $\mathcal{T}_2*\mathcal{T}_2$ are not $K_1$-injective.
% \end{cor}

% \color{black}

\section{A homotopy obstruction}

\noindent We construct a Hilbert $C(X)$-module to each unital $C^*$-algebra $B$, where $X$ is the set of states on $B$. Assuming that $B$ contains a non-unitary isometry, using Glicksberg's fixed-point theorem, we establish an obstruction for two specific unit vectors in $E$ to be homotopic in the ``unit sphere'' of $E$ (Lemma~\ref{lem_homotopy}). This obstruction will be used in the next section to derive a contradiction from the assumption that every unital properly infinite $C^*$-algebra is $K_1$-injective.

Let \(B\) be a unital \(C^*\)-algebra with state space \(X:= S(B)\). Define a $C(X)$-valued semi-inner product on $C(X,B)$ by
\begin{align*}
    \langle \xi,\eta \rangle(x):=x\big(\xi(x)^*\eta(x)\big), \qquad (\xi,\eta\in C(X,B),\;x\in X).
\end{align*}
By the \(C^*\)-algebra valued Cauchy--Schwarz inequality, the inner product defines a semi-norm on $C(X,B)$ by $\|\xi\| = \|\langle \xi, \xi \rangle \|^{1/2}$, for $\xi \in C(X,B)$.
Let \(\mathcal{N}\) be the \(C(X)\)-submodule of \(C(X, B)\) consisting of all $\xi \in C(X, B)$ with $\|\xi\|= 0$. The inner product \(\langle \,  \cdot \, , \, \cdot \, \rangle\) then descends to a \(C(X)\)-valued inner product on the quotient module \(C(X,B) / \mathcal{N}\), and the semi-norm defined above likewise descends to a norm on this quotient. Let \(E\) be the Hilbert \(C(X)\)-module obtained by taking 
 the completion of \(C(X, B)/ \mathcal{N}\) with respect to this norm. For a function \(\xi \in C(X, B)\), we denote by \([\xi]\) its image in \(E\). We denote by \(\mathcal{L}(E)\) the \(C^*\)-algebra of adjointable operators on \(E\). 
 
 Let $1_X$ denote the unit of $C(X)$, i.e., the constant function with value 1. For each $b \in B$ and $f \in C(X)$, let $1_X \otimes b$ and $f \otimes 1_B$ in $C(X,B)$ denote the constant function $(1_X \otimes b)(x) = b$, respectively, the function $(f \otimes 1_B)(x) = f(x) 1_B$, for $x \in X$. Set $$\Omega = [1_X \otimes 1_B] \in E.$$
 Note that $\langle \Omega, \Omega \rangle = 1_X$.
 For $b \in B$, $f \in C(X)$, and $\xi \in C(X,B)$, define $b \, \xi, f. \xi \in C(X,B)$ by $(b \, \xi)(x) = b \, \xi(x)$ and $(f.\xi)(x) = f(x) \xi(x)$, for $x \in X$.

\begin{lem}
\label{lem_E}
    Let $B$, $X$ and $E$ be as above. There are faithful $^*$-representations $\pi_B \colon B \to \mathcal{L}(E)$ and $\pi_X \colon C(X) \to \mathcal{L}(E)$ given by 
    \[\pi_B(b)[\xi] = [b \, \xi ] \qquad \pi_X(f) [\xi] = [f.\xi], \quad 
    (b \in B, \; f \in C(X), \; \xi \in C(X, B)).\]
    Moreover, $\Omega$ is a separating vector for both of these representations. 
\end{lem}

\begin{proof}
    Fix \(b \in B\), $f \in C(X)$, and  \(\xi \in C(X, B)\). Using that \(b^*b \leq \|b\|^2 1_B\), we have for each \(x \in X\) that
    \[0 \leq x\big((b \xi(x))^*(b \xi(x))\big)= x\big(\xi(x)^* b^*b \xi(x)\big) \leq \|b\|^2 x(\xi(x)^* \xi(x)) = \|b\|^2 \cdot \langle \xi, \xi \rangle(x).\]
    It follows that if \(\xi \in \mathcal{N}\), so is \(b \, \xi\), and hence \(\pi_B(b)\) descends to a well-defined operator on \(C(X,B)/\mathcal{N}\). Moreover, this operator is bounded by \(\|b\|\), and thus extends to an operator of norm at most \(\|b\|\) on \(E\). It is straightforward to check that \(\pi_B(b)\) is adjointable with adjoint \(\pi_B(b^*)\), and that the map \(\pi_B \colon B \to \mathcal{L}(E)\) is a \(^*\)-homomorphism. Similarly, $\langle f.\xi, f.\xi \rangle = \|f\|^2 \langle \xi, \xi \rangle$, which shows that also $\pi_X(f)$ descends to a well-defined operator on \(C(X,B)/\mathcal{N}\) of norm at most $\|f\|$, which in turns extends to an operator in $\mathcal{L}(E)$.
    
    We see that $\pi_B(b) \, \Omega = [1_X \otimes b]$ and that $\pi_X(f) \, \Omega = [f \otimes 1_B]$. As $\|[1_X \otimes b]\| = \|b\|$ and 
    $\|[f \otimes 1_B] \| = \|f\|$, it follows that $\Omega$ is separating for $\pi_B$ and $\pi_X$, which in particular shows that both representations are faithful.
\end{proof}

\begin{rmk}
    Note that if \(B\) has a faithful state, then \(\mathcal{N} = 0\) in the construction above. To see this, first note that the set of faithful traces is norm dense in \(S(B)\) if non-empty. Indeed, if \(\rho_0 \in S(B)\) is faithful and \(\rho\) is any other state on $B$, then \(\rho_\varepsilon =  \varepsilon\rho +(1- \varepsilon) \rho_0\) is a faithful state close to \(\rho\). Hence, if \(f \in C(X, B)\) is such that \(\langle f, f \rangle = 0\), then \(f(\rho) = 0\) for a dense subspace of \(\rho \in S(B)\), and hence \(f = 0\). In particular, \(\mathcal{N} = 0\) whenever \(B\) is separable. 
\end{rmk}

\noindent
We will from now on suppress \(\pi_B\) and $\pi_X$ and identify both $B$ and $C(X)$ with their images in \(\mathcal{L}(E)\). We remark that while both $B$ and $C(X)$ embed faithfully into $\mathcal{L}(E)$, the (canonical) $^*$-representation of $C(X,B)$ on $E$ is not faithful.

There is no continuous path of isometries connecting a proper isometry in a unital $C^*$-algebra to its unit. Indeed, the corresponding path of range projections would go from the unit to a proper sub-projection, which is impossible since homotopic projections are unitarily equivalent. The following lemma generalizes this observation to the Hilbert module we just described. 

\begin{lem}
    \label{lem_homotopy}
    Let \(B\) be a unital \(C^*\)-algebra with state space \(X\) and let \(E\) be the Hilbert \(C(X)\)-module constructed above. Suppose that \(B\) contains a proper isometry \(s\). Then there is no continuous path $(\xi_t)_{t\in [0,1]}$ from \(\xi_0 = \Omega\) to \(\xi_1 = s \, \Omega\) in \(E\) such that
    \begin{align}\label{homotopy}
        \langle\xi_t,\xi_t \rangle=1_{X}, \qquad  (t\in [0,1]).
    \end{align}
\end{lem}

\begin{proof}
    Assume to the contrary that there exists a continuous path $(\xi_t)_{t\in [0,1]}$ from \(\Omega\) to \(s \, \Omega\) satisfying \eqref{homotopy}. Upon piecewise approximating $\xi$ by elements in \(C(X, B)\), one can find $a\in C([0,1]\times X, B)$ such that $a(0,x)=1$, $a(1,x)=s$, for all $x \in X$, and 
    $\|\xi_t(x) - a (t,x)\| < 1/4$, for all $(t,x) \in [0,1] \times X$. The latter implies that
    \begin{equation} \label{eq:x}
        x\big(a(t,x)^*a(t,x)\big)>\frac{1}{2}
    \end{equation}
    for all $(t,x)$. For this $a$, we define two non-negative real valued functions on $[0,1]\times X$ by
    \begin{align*}
        m(t,x):=\min \sigma\big(a(t,x)^*a(t,x)\big),\qquad
        n(t,x) :=\min \sigma\big(a(t,x)a(t,x)^*\big), 
    \end{align*}
      for $(t,x) \in [0,1] \times X$.  Note the following:
    \begin{enumerate}
    \item[($\alpha$)] For each $(t,x) \in [0,1] \times X$, if $m(t,x)>0$ and $n(t,x)>0$, then $m(t,x)=n(t,x)$.
        \item[($\beta$)] $m(0,x)=n(0,x)=1$, for all $x \in X$.

        \item[($\gamma$)] $m(1,x)=1$ and $n(1,x)=0$, for all $x \in X$.
    \end{enumerate}
   ($\alpha$) follows from the well-know fact $\sigma(ab) \cup \{0\}=\sigma(ba) \cup \{0\}$ for any pair of elements \(a\) and \(b\) in a \(C^*\)-algebra. 

Following the terminology of \cite{GlicksbergFixedPoint}, if \(V\) is a topological vector space and \(S \subseteq Y\) is a closed subset with a map \(\Psi \colon S \to \mathcal{P}(X)\) whose values are non-empty convex sets, we say that \(\Psi\) is \textit{closed} if the set \(\bigcup_{s \in S} \{s\} \times \Psi(s)\), referred to as the \textit{graph} of \(\Psi\), is closed in the product topology on \(V \times V\). 

Define $G \colon [0,1] \times X \to \mathcal{P}(X)$, where $\mathcal{P}(X)$ denotes the power set of $X$, by
\begin{align*}
    G(t,x):=\big\{\rho\in X:\rho\big(a(t,x)^*a(t,x)\big)=m(t,x)\big\}, \quad (t,x) \in [0,1] \times X,
\end{align*}
and observe that $G(t,x)$ is a non-empty, convex subset of the state space $X$, in fact a face. We prove that the graph
\begin{align*}
    \{\left((t,x),\rho\right):(t,x)\in [0,1]\times X, \; \rho\in G(t,x)\}\subseteq ([0,1]\times X)\times X
\end{align*}
of $G$ is closed. Indeed, assume that $(t_i,x_i)\to (t,x)$ in $[0,1] \times X$, and $\rho_i\in G(t_i,x_i)$ converges to $\rho\in X$.
Then 
\begin{align*}
   & |m(t_i,x_i)-\rho\big(a(t,x)^*a(t,x)\big)|=|\rho_i\big(a(t_i,x_i)^*a(t_i,x_i)\big)-\rho\big(a(t,x)^*a(t,x)\big)|\\
    \leq \; &\|a(t_i,x_i)^*a(t_i,x_i)-a(t,x)^*a(t,x)\|
     +|(\rho_i-\rho)(a(t,x)^*a(t,x))| \to 0,
\end{align*}
and by the continuity of $m$, we have that $m(t,x)=\rho\big(a(t,x)^*a(t,x)\big)$. Therefore $\rho\in G(t,x)$ and the graph of $G$ is closed.

Let  $c\colon \mathbb R\to [0,1]$ be the normalizing function satisfying $c(t)=t$, for $t \in [0,1]$, $c(t) = 0$, for $t < 0$, and $c(t) = 1$, for $t >1$.
Define $\Phi \colon [0,1] \times X \to \mathcal{P}([0,1] \times X)$ 
\begin{align*}
    \Phi(t,x)=\{c(t+2n(t,x)-m(t,x))\}\times G(t,x), \qquad (t \in [0,1], \, x \in X).
\end{align*}
Then, since $[0,1]\times X$ is convex and compact, each $\Phi(t,x)$ is a non-empty convex set. Moreover, since the graph of $G$ is closed, the graph of \(\Phi\) is closed. Hence, by Glicksberg's fixed-point theorem, \cite{GlicksbergFixedPoint}, there is a point $(t_0,x_0) \in [0,1] \times X$ such that 
\begin{equation} \label{eq:fixed}
(t_0,x_0)\in \Phi(t_0,x_0).
\end{equation}
Use ($\beta$) and ($\gamma$) above to see that $\Phi(0,x) = \{1\} \times G(0,x)$ and $\Phi(1,x) = \{0\} \times G(1,x)$.
Hence, $t_0$ cannot be $0$ or $1$, so $t_0\in (0,1)$. Now,
\begin{align*}
    m(t_0,x_0)=x_0\big(a(t_0,x_0)^*a(t_0,x_0)\big)>\frac{1}{2}, \qquad t_0 = t_0 + 2n(t_0,x_0)-m(t_0,x_0),
\end{align*}
by \eqref{eq:x}, \eqref{eq:fixed}, and the definition of $c$. This, however, is incompatible with ($\alpha$) above.
\end{proof}

\section{Proof of the main theorem and applications}

\noindent Let $E$ be the Hilbert $C(X)$-module from the last section, where we replace $B$ by the Cuntz algebra $\mathcal{O}_2$, and where $X$ the state space $S(\mathcal{O}_2)$ of $\mathcal{O}_2$. Let $s,t$ be the canonical generators of $\mathcal{O}_2$ satisfying $1_{\mathcal{O}_2} = s^*s=t^*t=ss^*+tt^*$. Denote by $\mathcal{K}(E)$ the $C^*$-algebra of compact operators on $E$. By Lemma \ref{lem_E}, upon suppressing the $^*$-representations $\pi_B$ and $\pi_X$, we may view $\mathcal{O}_2$ and $C(X)$ as a unital sub-$C^*$-algebras of $\mathcal{L}(E)$. Set
\begin{align*}
    A:=C^*\big(\mathcal{O}_2,C(X),\mathcal{K}(E)\big)\subseteq\mathcal{L}(E).
\end{align*}
Note that $A$ is unital and properly infinite, since it contains a unital copy of $\mathcal{O}_2$. Moreover, \(A\) is a \(C(X)\)-algebra since \(C(X)\) lies in the center of \(A\). We remark that since \(C(X) \cap \mathcal{K}(E) = \mathcal{O}_2 \cap \mathcal{K}(E) = 0\), it follows that \(A/\mathcal{K}(E) \cong C(X) \otimes \mathcal{O}_2\), so $A$ is an extension of  \(C(X) \otimes \mathcal{O}_2\) by \(\mathcal{K}(E)\). Since \(\mathcal{O}_2\) is nuclear, so is \(\mathcal{K}(E)\), and it follows that \(A\) is nuclear. 

For $\xi,\eta\in E$, denote by $\Theta_{\xi,\eta}\in\mathcal{K}(E)$
the rank-one operator defined by
\begin{align*}
    \Theta_{\xi,\eta}(\zeta):=\langle\xi,\zeta\rangle\eta,
    \qquad (\zeta\in E).
\end{align*}
Let $p:=\Theta_{\Omega,\Omega}$ and $q:=\Theta_{s \, \Omega,s \, \Omega}$ be the projections in $\mathcal{K}(E) \subseteq A$ onto the sub-modules of $E$ generated by $\Omega$ and $s\, \Omega$, respectively. We summarize several properties of the projections $p$ and $q$ in the next lemma.

\begin{lem}\label{1-q is full proper} \mbox{}
\begin{enumerate}
    \item $p$ and $q$ are  equivalent, but not homotopic, in $A$.
    \item $1_A-p$ and $1_A-q$ are full in $A$.
    \item $1_A-q$ is properly infinite in $A$.
\end{enumerate}
\end{lem}

\begin{proof} (i). Note that $s \, \Theta_{\Omega,\Omega} \, s^* = \Theta_{s \, \Omega, s\, \Omega}$. Hence $sps^* = q$, showing that $p$ and $q$ are equivalent. Suppose, to reach a contradiction, that $p$ and $q$ are homotopic in $A$. Then, e.g., by \cite[Proposition 2.2.6]{RLLAnIntroductionKTheory}, there exists a unitary $u \in U_0(A)$ such that $q=upu^*$. Set $s' = up+s(1_A-p)$. Then $s'$ is a non-unitary isometry in $A$ and $s'p = up$.
Let $(u_t)_{t \in [0,1]}$ be a continuous path of unitaries in $A \subseteq \mathcal{L}(E)$ with $u_0=1_A$ and $u_1 = u$. Set $\xi_t = u_t \, \Omega \in E$. Then $\langle \xi_t, \xi_t \rangle = \langle \Omega, \Omega \rangle = 1_X$, 
$\xi_0 = \Omega$, and $\xi_1=u \, \Omega=s'\, \Omega$,
since $p \, \Omega = \Omega$. This, however, contradicts Lemma~\ref{lem_homotopy}.

(ii) and (iii). Since
    \begin{align*}
        1_A-q=1_A-sps^*\geq 1_A-ss^*=rr^* \sim 1_A,
    \end{align*}
    and since $1_A$ is properly infinite, we see that $1_A-q$ is full and properly infinite in $A$.

    To see that $1_A-p$ is full, let $J$ be the closed two-sided ideal in $A$ generated by $1_A-p$. Then $1_A + J = p+J$ in $A/J$, and $pAp = C(X) \cdot p \cong C(X)$ is abelian, which shows  that $A/J$ is abelian. This entails that the image of $\mathcal{O}_2 \subseteq A$ in $A/J$ must be zero, which implies that $1_A \in \mathcal{O}_2 \subseteq J$, so $J=A$, as desired. 
\end{proof}

\noindent 
For $x\in X$, consider the ideal $I_x:=C_0(X\setminus\{x\})A$ of $A$ and the fiber $A_x:=A/I_x$. For any $a\in A$, denote by $a_x$ the image of $a$ in $A_x$. Similarly, if \(F\) is a closed subset of \(X\), we denote by \(I_F := C_0(X \setminus F)A\) and \(A_F := A/ I_F\) and \(a_F\) the image in \(A_F\) of \(a \in A\).

\begin{lem}\label{1-p is proper}
    For every $x\in X$, the projection $1_{A_x}-p_x$ is properly infinite in $A_x$.
\end{lem}

\begin{proof}
%Set $H:=(1-p)A(1-p).$ Since $C(X)$ is contained in the center of $A$, both $A$ and $H$ are unital $C(X)$-algebras, where the $C(X)$-algebra structure on $H$ is induced by the map $f\mapsto f(1-p)$. For $x\in X$, let $I^A_x:=C_0(X\setminus\{x\})A$ and $I^H_x:=C_0(X\setminus\{x\})H$ the ideal of $A$ and $H$, respectively and denote the corresponding fibers by $A_x:=A/I_x^A$ and $H_x:=H/I_x^H$. For any $a\in A$, we deote by $a_x$ the image of $a$ in $A_x$. Since $I_x^H=(1-p)I_x^A(1-p)$, we may identify $H_x\cong(1-p_x)A_x(1-p_x)$.

%By \cite[Theorem~5.5]{BRRProperlyInfinite}, it suffices to show that $H_x$ is properly infinite for every $x\in X$. Equivalently, we must show that $1-p_x$ is properly infinite in $A_x$. 
Fix $x \in X$.
We first prove that $p_x$ and $q_x$ are homotopic in $A_x$. Set $\alpha = x(s) \in \mathbb{C}$ and fix $\lambda\in \mathbb{T}\subseteq \mathbb{C}$ such that $\lambda \alpha = |\alpha|$. Note that $|\alpha| \le 1$.
For $t \in [0,1]$, define
    \begin{align*}
        a_t:=(1-t)1_{A_x}+t\lambda \, s_x\in A_x,\qquad \gamma_t = (1-t)^2+t^2+2t(1-t)|\alpha|\geq \frac{1}{2}.
    \end{align*}
 Note that $a_0 = 1_{A_x}$, $a_1 = \lambda \, s_x$, and $\gamma_0=\gamma_1=1$. Since $psp = \langle \Omega, s \, \Omega \rangle \, p$ and $\langle \Omega, s \, \Omega \rangle(x) = x(s) = \alpha$, we see that $p_xs_xp_x=(psp)_x= \alpha  \, p_x$. 
    A brief calculation now shows that
        $p_xa_{t}^*a_tp_x=\gamma_{t} \, p_x$, for all $t \in [0,1]$.
    Therefore,
     $e_{t}:=\gamma_t^{-1} a_tp_xa_t^* \in A_x$ satisfies 
     \begin{align*}
         e_{t}^2=\gamma_t^{-2}a_{t}(p_xa_{t}^*a_{t}p_x)a_{t}^*=\gamma_{t}^{-1}a_{t}p_xa_{t}^*=e_{t}.
     \end{align*}
      Thus $(e_{t})_{t}$ is a continuous path  of projections in $A_x$ connecting $e_0 = p_x$ and $e_1 = q_x$.

      Being homotopic, it follows in particular that $p_x$ and $q_x$ are unitarily equivalent in $A_x$, and thus $1_{A_x}-p_x \sim 1_{A_x}-q_x$. As $1_A -q$ is properly infinite in $A$, by Lemma~\ref{1-q is full proper}, it follows that $1_{A_x}-q_x$ is properly infinite in $A_x$, which then implies that $1_{A_x}-p_x$ is properly infinite being equivalent to $1_{A_x}-q_x$.
\end{proof}

\begin{proof}[Proof of Theorem~\ref{main theorem}]
    Suppose, towards a contradiction, that every unital properly infinite $C^*$-algebra is $K_1$-injective. By the equivalence of (i) and (ii) in Theorem~\ref{thm BRR}, we see that  $1_A-p$ is properly infinite in $A$. Indeed,  \((1_A-p)A(1_A-p)\) is a \(C(X)\)-algebra with fibers \((1_{A_x}-p_x)A_x(1_{A_x}-p_x)\), for \(x \in X\), which in Lemma~\ref{1-p is proper} were shown to be properly infinite. Hence \((1_A-p)A(1_A-p)\) is properly infinite.
   
    Since $1_A-p$ and $1_A-q$ are full and properly infinite projections and $p \sim q$, cf.\ Lemma~\ref{1-q is full proper}, it follows from  \cite[Lemma~2.4]{BRRProperlyInfinite} that there exists $u\in U(A)$ such that $[u]=0$ in $K_1(A)$ and $upu^* = q$. 
By our assumption, the properly infinite $C^*$-algebra $A$ is $K_1$-injective, so $u\in U_0(A)$, but this would imply that $p \sim_h q$, in contradiction with Lemma~\ref{1-q is full proper}.
This completes the proof.
\end{proof}

\noindent We remark that the proof of Theorem \ref{main theorem} does not show that the properly infinite $C(X)$-algebra $A$ fails to be $K_1$-injective; it only shows that some properly infinite $C^*$-algebra fails to be $K_1$-injective! Nonetheless, we expect that $A$ actually does fail to be $K_1$-injective, and if it is not, then \((1-p_F)A_F(1-p_F)\) is properly infinite and not \(K_1\)-injective for some closed neighborhood \(F\) in \(X\). The existence of this subset follows from Propositon \ref{prop:fibers} below: If \(1-p\) is properly infinite, then \(A\) itself must fail to be \(K_1\)-injective by the proof of Theorem \ref{main theorem}. In any case, since \(A\) is nuclear, this shows that there is a nuclear, properly infinite, unital \(C^*\)-algebra that fails to be \(K_1\)-injective. 

\begin{prop}
\label{prop:fibers}
    Suppose that \(D\) is a \(C(X)\)-algebra that is not properly infinite, all of whose fibers are properly infinite. Then there exists a closed non-empty subset \(F \subseteq X\) such that \(D_F\) is properly infinite and not \(K_1\)-injective. 
\end{prop}

\begin{proof}
    By \cite[Lemma 2.10]{BRRProperlyInfinite}, there is a finite cover of closed neighborhoods \(\{F_1, \ldots, F_n\}\) in \(X\) such that \(D_{F_k}\) is properly infinite for \(k = 1, \ldots, n\). Let \(k\) be the smallest number such that \(D_{F_1 \cup \cdots \cup F_{k+1}}\) is not properly infinite. We claim that \(D_{(F_1 \cup \cdots \cup F_{k+1}) \cap F_k}\) is properly infinite and not \(K_1\)-injective. Indeed, it is properly infinite as a quotient of the properly infinite \(C^*\)-algebra \(D_{F_k}\). Moreover, if it were \(K_1\)-injective, then \cite[Proposition 2.7]{BRRProperlyInfinite} would imply that \(D_{F_1 \cup \cdots \cup F_{k+1}}\) were properly infinite, which is a contradiction. In particular, \(F = (F_1 \cup \cdots \cup F_k) \cap F_{k+1}\) is non-empty. 
\end{proof}

Leaving $A$ alone, we can use the equivalent conditions of \cite[Theorem 5.5]{BRRProperlyInfinite}, in combination with our Theorem~\ref{main theorem}, to exhibit a concrete properly infinite $C^*$-algebra that is not $K_1$-injective, as well as drawing other conclusions about proper infiniteness of $C^*$-algebras:
    
\begin{cor} \label{cor:BRR} \mbox{}
\begin{enumerate}
    \item The unital free product $C^*$-algebra $\mathcal{O}_\infty * \mathcal{O}_\infty$ is properly infinite and not $K_1$-injective.
    \item The $C([0,1])$-algebra 
    $$A = \big\{ f \in C([0,1], \mathcal{O}_\infty * \mathcal{O}_\infty) : f(0) \in \iota_1(\mathcal{O}_\infty), \; 
    f(1) \in \iota_2(\mathcal{O}_\infty)\big\},$$
    where $\iota_1$ and $\iota_2$ are the canonical inclusions of the first, respectively, the second copy of $\mathcal{O}_\infty$ into 
    $\mathcal{O}_\infty * \mathcal{O}_\infty$, has properly infinite fibers, namely 
    $$A_t = \mathcal{O}_\infty * \mathcal{O}_\infty, \quad (t \in (0,1)), \qquad A_t = \mathcal{O}_\infty, \quad (t = 0, \; t=1),$$ 
    but is not itself properly infinite.
    \item There exist properly infinite $C^*$-algebras $A_1$, $A_2$, $B$, and surjective $^*$-ho\-mo\-mor\-phisms $\pi_j \colon A_j \to B$, $j=1,2$, such that the pull-back $C^*$-algebra 
    $$A = \{(a_1,a_2) : a_1 \in A_1, \; a_2 \in A_2, \; \pi_1(a_1)= \pi_2(a_2)\}$$
    is not properly infinite.
\end{enumerate}    
\end{cor} 

\noindent It is known that $K_1(\mathcal{O}_\infty * \mathcal{O}_\infty)=0$, so (i) says that the unitary group of $\mathcal{O}_\infty * \mathcal{O}_\infty$ is not connected. 

It seems likely that the unital free product $A * B$ of (most) unital $C^*$-algebras $A$ and $B$ fails to be $K_1$-injective. Note that $A * B$ is properly infinite if one of $A$ and $B$ is properly infinite. By \cite[Proposition 5.1]{BRRProperlyInfinite}, if both $A$ and $B$ are properly infinite, if $p \in A$ and $q \in B$ are projections such that $p \sim 1_A$, $q \sim 1_B$, if $1_A -p$ and $1_B-q$ are properly infinite and full, and if $\iota_1(p)$ is not homotopic to $\iota_2(q)$ in $A * B$, then $A * B$ is not $K_1$-injective. 

(ii) gives a concrete violation of the second statement of Theorem~\ref{thm BRR}, with $X = [0,1]$. By inspection of the proof of \cite[Theorem 5.5]{BRRProperlyInfinite} we can give an explicit example of the pull-back $C^*$-algebra in (iii), based on (ii). Namely, take 
\begin{align*}
A_1 &= \big\{ f \in C([0,1/2], \mathcal{O}_\infty * \mathcal{O}_\infty) : f(0) \in \iota_1(\mathcal{O}_\infty)\big\}, \\
A_2 &= \big\{ f \in C([1/2,1], \mathcal{O}_\infty * \mathcal{O}_\infty) : 
    f(1) \in \iota_2(\mathcal{O}_\infty)\big\},
\end{align*}
and $B = \mathcal{O}_\infty * \mathcal{O}_\infty$. Let $\pi_1$ and $\pi_2$ be evaluation at $t = 1/2$. Then $\iota_1(\mathcal{O}_\infty)$ is a unital sub-$C^*$-algebra of $A_1$ and $\iota_2(\mathcal{O}_\infty)$ is likewise a unital sub-$C^*$-algebra of $A_2$, so $A_1$ and $A_2$ are properly infinite. 
 The non-properly infinite $C^*$-algebra $A$ from (ii) is seen to be the pull-back of $A_1$ and $A_2$.

\section*{AI statement}
\noindent
The proof was developed using Open AI's ChatGPT Astra 6.2. The exposition of the result is due to the authors, who take full responsibility for the final manuscript. ChatGPT has been used to identify typos.

\bibliographystyle{alpha}
\bibliography{main}

\end{document}